\documentclass[11pt]{article} 
\usepackage{cancel}
\usepackage[english]{babel}
\usepackage[utf8x]{inputenc}
\usepackage{amsmath}
\usepackage{amsthm}
\usepackage{graphicx}
\usepackage{color}
\usepackage{amsfonts}
\usepackage{epstopdf}
\usepackage{float}
\usepackage{hyperref}
\usepackage[dvipsnames]{xcolor}
\usepackage{caption}
\usepackage{subcaption}
\usepackage{tikz}
\usepackage{makeidx}
\usepackage{amssymb}
\usepackage[pagewise]{lineno}
\usepackage{verbatim} 

\usepackage{hyperref}  

\newtheorem*{hypothesis}{Hypothesis (H)}

\newcommand{\HypH}{\hyperref[hyp:H]{(H)} }

\makeindex

\usepackage{dsfont}
\usepackage{algorithm}%
\usepackage{algorithmicx}%
\usepackage{algpseudocode}
\usepackage{soul}

\title{Lack of terminal null controllability for abstract time-fractional evolution equations}

\author{Salah-Eddine Chorfi\thanks{Laboratory of Mathematics, 
Modeling and Automatic Systems, Faculty of Sciences Semlalia, 
Cadi Ayyad University, B.P. 2390, Marrakesh, Morocco.
E-mails: {\tt s.chorfi@uca.ac.com}, 
{\tt f.ettahri@uca.ac.ma}, {\tt maniar@uca.ac.ma}.}
\and Fouad Et-tahri\footnotemark[1]\textsuperscript{ ,}\thanks{Corresponding author.}
\and Lahcen Maniar\footnotemark[1]\textsuperscript{ ,}\thanks{Vanguard Center, 
Mohammed VI Polytechnic University (UM6P), Benguerir, Morocco.
\newline
E-mail: {\tt Lahcen.Maniar@um6p.ma}.}}

\begin{document}
\maketitle
\numberwithin{equation}{section}
\newtheorem{theorem}{Theorem}
\numberwithin{theorem}{section}
\newtheorem{proposition}[theorem]{Proposition}
\newtheorem{conjecture}{Conjecture}
\newtheorem{fact}[theorem]{Fact}
\newtheorem{lemma}[theorem]{Lemma}
\newtheorem{step}{Step}
\newtheorem{corollary}[theorem]{Corollary}
\theoremstyle{remark}
\newtheorem{remark}[theorem]{Remark}
\newtheorem{definition}[theorem]{Definition}
\newtheorem{example}[theorem]{Example}

\noindent
\textbf{Abstract:} 
We study terminal $L^\infty$-null controllability of Caputo evolution equations of order $0 < \alpha < 1$ with bounded control operators. For a positive self-adjoint operator with compact resolvent in an infinite-dimensional Hilbert space, we prove an abstract non-controllability criterion based on a semigroup estimate on an infinite-dimensional subspace. The proof combines Mittag–Leffler asymptotics, compactness, and subordination. Applied to the Dirichlet Laplacian on a bounded open set, the abstract result excludes null controllability with controls bounded in time whenever the control region is separated from a nonempty open uncontrolled set. In contrast, full actuation admits an explicit time-independent null control. These results distinguish terminal null controllability from permanent rest and identify the role of the control configuration in time-fractional dynamics.


\noindent
\textbf{Abbreviated title:} Failure of Null Controllability for Time-Fractional Equations


\noindent

\noindent
\allowdisplaybreaks
\newpage

\section{Introduction}
Time-fractional evolution equations provide a powerful framework for modeling anomalous diffusion and propagation phenomena with
memory effects. They arise naturally in various physical and biological contexts, including transport in porous and heterogeneous
media, boundary layer problems, diffusion in biological tissues, and quantum systems; see, e.g., \cite{MetzlerKlafter2000,Mainardi2010,Magin2006,CMY24,CEMY26,CEMY262}, for physical motivations, applications, and further references.

Driving the state to zero at a prescribed final time does not necessarily ensure that the system remains at rest after the control is switched off, owing to the persistent influence of its history. This observation has motivated the introduction of memory-type null controllability \cite{ChavesZhangZuazua2017}.

Let \(T>0\) be a fixed time horizon, and consider two real, separable Hilbert spaces \(H\) and \(U\), where \(H\) is assumed to be infinite-dimensional. In this paper, we investigate the null controllability of the following time-fractional evolution equation
\begin{equation}\label{sys:frac time}
	\begin{cases}
		\partial_{0,t}^{\alpha} y(t)+Ay(t)=Bu(t), & 0<t<T,\\
		y(0)=y_0\in H,
	\end{cases}
\end{equation}
where \(\partial_{0,t}^{\alpha}\) denotes the Caputo fractional derivative of order \(\alpha\in(0,1)\), defined for sufficiently regular functions \(y\) by
\begin{equation*}\label{cap01}
	\partial_{0,t}^{\alpha}y(t)
	=\frac{1}{\Gamma(1-\alpha)}
	\int_0^t (t-\tau)^{-\alpha}y'(\tau)\,\mathrm{d}\tau,
\end{equation*}
with \(\Gamma\) denoting the classical Gamma function. Throughout the paper, the dynamics of system \eqref{sys:frac time} are governed by the operator \(A:\mathcal{D}(A)\subset H\to H\), which is assumed to be densely defined, self-adjoint and positive, with compact resolvent. The operator \(B\in\mathcal{L}(U,H)\) represents the control operator, \(u:(0,T)\to U\) is the control function, and \(y_0\in H\) is the initial state.

We say that the system \(\eqref{sys:frac time}\) is terminally null controllable in time \(T>0\) if, for every initial state \(y_0\in H\), there exists a control \(u\in L^\infty(0,T;U)\) such that the corresponding solution satisfies $y(T)=0.$ No condition is imposed on the state after \(T\). For the classical Dirichlet heat equation on a smooth bounded domain $\Omega$, any nonempty open control region $\omega$ suffices, with controls bounded in time. For the Caputo equation of order \(0<\alpha<1\), we prove that terminal null controllability fails whenever \(\Omega\setminus\overline{\omega}\ne\varnothing\). Under full actuation (\(\omega=\Omega\)), however, every initial state can be driven to zero by a time-independent control.

The solution to system \eqref{sys:frac time} is given by the following Duhamel formula:
\begin{equation*}
	\begin{split}
		y(t)=E_{\alpha,1}(-t^\alpha A)y_0+\int_0^t (t-s)^{\alpha-1}E_{\alpha,\alpha}(-(t-s)^\alpha A)Bu(s)\,\mathrm{d}s,
	\end{split}
\end{equation*}
where $E_{\alpha,\beta}$ denotes the Mittag--Leffler function. In the context of controllability, it is essential to ensure that the solutions belong to \(C([0,T];H)\). For this purpose, in the classical case \(\alpha=1\), square-integrable controls, namely \(u\in L^2(0,T;U)\), are commonly employed, as they ensure this regularity under suitable assumptions on the control operator (see Chapter 2 of \cite{coron2007control}). However, in the time-fractional setting \(0<\alpha<1\), the situation is different due to the singular behavior near $t=0$ of the associated solution operator
\[
\mathcal P_\alpha(t)=t^{\alpha-1}E_{\alpha,\alpha}(-t^\alpha A),
\]
which exhibits a singularity of order \(t^{\alpha-1}\) as \(t\to0^+\). Consequently, square-integrability of the control alone does not, in general, guarantee the continuity of the convolution term
\[
t\longmapsto \int_0^t \mathcal P_\alpha(t-s)Bu(s)\,\mathrm{d}s
\]
for every $0<\alpha<1$. To overcome this difficulty, we consider essentially bounded controls, \(u\in L^\infty(0,T;U)\). Under suitable assumptions on the control operator, for instance, \(B\in\mathcal L(U,H)\), the continuity of the corresponding solutions follows from the \(L^1\)-\(L^\infty\) convolution estimate, since the fractional kernel is locally integrable. This choice also provides a convenient framework for establishing the well-posedness of the controlled system.

We denote by \(\|\cdot\|_H\) the norm in \(H\) and by \(\langle\cdot,\cdot\rangle_H\) its inner product. Similarly, we denote by \(\|\cdot\|_U\) and \(\langle\cdot,\cdot\rangle_U\) the norm and inner product in \(U\). As we shall prove, the following observability inequality characterizes the terminal controllability property: there exists a positive constant \(C\) such that
\begin{equation} \label{ob_ineg}
	\|E_{\alpha,1}(-T^\alpha A)z_T\|_H\le C\int_{0}^{T}\|B^* t^{\alpha-1}E_{\alpha,\alpha}(-t^\alpha A)z_T\|_U \, \mathrm{d}t
\end{equation}
holds for every \(z_T\in H\).

In the infinite-dimensional setting, the situation depends strongly on the control's spatial distribution. In particular, when \(U=H\) and \(B=I\), corresponding to full actuation (that is, when the control acts on the entire spatial domain), we prove that the system \(\eqref{sys:frac time}\) is terminal null controllable using a time-independent control (see Theorem \ref{tm:Full}).

Pandolfi~\cite{Pandolfi2021} obtained an obstruction to reaching zero at the terminal time for a class of diffusion equations with memory
that includes the Caputo heat equation. His distributed reachable set is defined using controls in \(C_c^\infty(\omega\times(0,T))\),
whereas our controls belong to \(L^\infty(0,T;L^2(\omega))\) and may remain active arbitrarily close to \(T\). For the Caputo heat equation, the observability estimate stated by Xue~\cite[Theorem~1.1]{xue2017observability}, applied to a sufficiently small interior ball observed throughout \((0,T)\), would imply \eqref{ob_ineg} by the Cauchy--Schwarz inequality in space. Theorem~\ref{tm:noweakconheat} shows that \eqref{ob_ineg} fails already in this case.

The abstract obstruction comes from the behavior of high frequencies. For fixed \(T>0\), the multiplier \(\lambda E_{\alpha,1}(-\lambda T^\alpha)\) tends to the positive limit \(\frac{T^{-\alpha}}{\Gamma(1-\alpha)}\), whereas \(\lambda e^{-T\lambda}\) tends to zero as $\lambda\to \infty$. We combine this asymptotic with subordination to obtain a sufficient condition for failure of terminal null controllability in terms of the observed semigroup \(B^*Ae^{-sA}\). Our approach relies on the subordination principle (see, e.g., \cite[Chapter 3]{Bazh2001}), which allows us to express the fractional solution operator \(\mathcal P_\alpha\) in terms of the semigroup $(e^{-tA})_{t\ge 0}$ generated by \(-A\):
\begin{equation*}
	\mathcal{P}_\alpha(t)
	=\alpha t^{\alpha-1}\int_0^\infty
	\theta M_\alpha(\theta)e^{-t^\alpha\theta A}\,\mathrm{d}\theta,
	\qquad t>0,
\end{equation*}
where $M_\alpha$ is the M-Wright function defined in \eqref{M-Wright function}.

This representation yields the following semigroup criterion for the pair \((A,B)\), which implies the failure of terminal null controllability, as established in Theorem \ref{thmnc}:
\begin{hypothesis}
	\hypertarget{hyp:H}{}
	There exist a closed infinite-dimensional subspace $E\subset H$, with $E\cap \mathcal{D}(A)$ dense in $E$, and constants $M>0$ and $\gamma < 1$ such that
	\begin{equation}
		\|B^{*}Ae^{-sA}v\|_{U}\leq M s^{-\gamma}\|v\|_H,\quad s>0,\quad v\in E. \label{semigroup criterion}
	\end{equation}
\end{hypothesis}\noindent

In the classical setting of interior control, where the control acts only on a prescribed subdomain separated from the rest of the spatial domain by a nonempty open set, we show that this criterion applies to the classical heat semigroup; see Lemma \ref{lm:heat_semigroup criterion} and Theorem \ref{tm:noweakconheat}.

More generally, the criterion applies to semigroups satisfying the Davies–Gaffney estimate, also known as \(L^2\)-\(L^2\) off-diagonal estimates (see Definition \ref{df:Davies–Gaffney estimate}). This class includes semigroups generated by elliptic divergence-form operators, as well as classical one-dimensional degenerate elliptic operators.

\subsection*{\textbf{State of the art on null controllability}}
The controllability of time-fractional evolution equations depends on the interaction between temporal memory and the spatial action of the control. For the Caputo equation \eqref{sys:frac time}, the homogeneous solution operator is $\mathcal{S}_\alpha(t)=E_{\alpha,1}(-t^\alpha A)$, where $E_{\alpha,1}$ denotes the Mittag--Leffler function. The spectral analysis developed by Sakamoto and Yamamoto~\cite{SakamotoYamamoto2011} provides a basic framework for these equations in Hilbert spaces. In particular, for every fixed $t>0$,
\[
E_{\alpha,1}(-\lambda t^\alpha)
\sim \frac{1}{\Gamma(1-\alpha)t^\alpha\lambda}
\qquad (\lambda\to\infty).
\]
This algebraic attenuation of high frequencies changes the observability problem substantially. Consequently, arguments relying on exponential spectral damping cannot be transferred directly.

An essential distinction concerns the meaning of null controllability. \emph{Terminal null controllability} requires only $y(T)=0$, whereas \emph{controllability to rest} requires the state to remain zero, i.e., $y(t)=0$ for all $t\geq T$ after the control has been switched off. For a fractional derivative, the latter requirement also constrains the accumulated memory. L\"u and Zuazua~\cite{lu2016lack} proved that this stronger property fails for fractional-in-time ODEs and PDEs, including finite-dimensional systems with full-dimensional control. Their result therefore identifies a fundamental obstruction to finite-time rest, but does not by itself exclude the weaker condition $y(T)=0$.

Several positive results concern \emph{approximate controllability}. Fujishiro and Yamamoto~\cite{fujishiro2014} established
approximate controllability for time-fractional diffusion equations with interior controls, using a unique continuation property for the
adjoint equation. Fujishiro~\cite{ffujishiro2014} investigated the corresponding problem with Dirichlet boundary controls.
Keyantuo and Warma~\cite{KeyantuoWarma2016} obtained interior approximate controllability for fractional wave equations with
$1<\alpha<2$ in a framework involving nonnegative self-adjoint operators. For equations involving both a fractional time derivative
and a spatial fractional Laplacian, Warma~\cite{Warma2019} proved approximate controllability from an exterior open set. These results
establish density of reachable states; they do not supply the quantitative observability inequality needed for null controllability.

The literature also contains positive null-controllability claims. Yang~\cite{Yang2017} proposed a moment-method approach based on
biorthogonal families associated with Mittag--Leffler functions. Xue~\cite{xue2017observability} asserted an interior observability inequality from measurable space--time sets and a corresponding null-controllability result. However, the comparison used in Lemma~2.3 of~\cite{xue2017observability}
is incompatible with the large-argument asymptotics of the Mittag--Leffler function. With $s=\lambda^{\frac1\alpha}t$, the truncated
Laplace integral appearing there is $\mathcal{O}(\frac{e^{-s}}{s})$, while $E_{\alpha,1}(-s^\alpha)\sim \frac{s^{-\alpha}}{\Gamma(1-\alpha)}$. Consequently, the asserted uniform two-sided comparison cannot hold, and the argument does not establish the stated observability estimate. This discrepancy motivates a direct examination of terminal observability that retains the actual algebraic spectral behavior. We refer to Section \ref{subsecxue} for a detailed discussion. Temporal memory significantly affects the observability properties of evolution equations, as illustrated by recent results on sampling observability for heat equations with memory \cite{MaWangZhang2026}. We finally refer to the recent papers \cite{BPET2026, BCEM26} on the averaged controllability of classical and time-fractional Schrödinger equations involving random quantum diffusivity.

The present work addresses terminal null controllability with controls in $L^\infty(0,T;U)$ for a self-adjoint positive operator $A$ and a bounded control operator $B$. We establish obstructions under explicit spectral or spatial localization hypotheses on the pair $(A,B)$.
In particular, for the Dirichlet Laplacian, a fixed interior control region separated from a nonempty uncontrolled
region yields failure of null controllability. The assumptions on the control configuration are essential: self-adjointness of $A$ and boundedness of $B$ alone do not imply this failure, since full actuation $B=I$ permits terminal null controllability by bounded-in-time controls. Thus, the obstruction studied here concerns the interaction between fractional dynamics and restricted actuation, while the impossibility of permanent rest has a different scope.

\subsection*{\textbf{Structure of this paper}} Section~\ref{Sec2} recalls the fractional derivatives and the properties of the
Mittag--Leffler and Wright functions used throughout the paper. Section~\ref{Sec3} establishes well-posedness and characterizes terminal null controllability by an \(L^1\)-in-time observability inequality for the adjoint system. In Section~\ref{Sec4}, we provide a semigroup criterion for the failure of this observability inequality and construct a time-independent null control in the case of full actuation. Section~\ref{Sec5} applies the criterion to the time-fractional Dirichlet heat equation when \(\Omega\setminus\overline{\omega}\neq\varnothing\) and gives a counterexample to Xue's observability estimate. Section~\ref{Sec6} discusses conclusions and possible extensions. Appendix \ref{Appendix:B} recalls the Davies--Gaffney estimates used in the heat equation application.

\subsection*{\textbf{Notations}}
In what follows, we set \(\mathbb{N}=\{0,1,2,\ldots\}\), the set of nonnegative integers. We denote by $\sigma(A) = \{\lambda_n\}_{n\in \mathbb{N}}\subset [0,\infty)$ the spectrum of $A$ such that
$$0\le \lambda_0 \le \lambda_1 \le \cdots \le \lambda_n \le \cdots\to \infty,$$
and by $\{e_n\}_{n\in \mathbb{N}}\subset \mathcal{D}(A)$ an associated orthonormal basis of eigenvectors. We denote by $I$ the identity operator on $H$. For two normed linear spaces \(H_1\) and \(H_2\), we denote by \(\mathcal{L}(H_1,H_2)\) the space of all continuous linear operators from \(H_1\) into \(H_2\), endowed with the usual operator norm \(\|\cdot\|_{\mathcal{L}(H_1,H_2)}\). When \(H_2=H_1\), we simply write \(\mathcal{L}(H_1)\) instead of \(\mathcal{L}(H_1,H_1)\).

\section{Preliminaries on fractional differentiation} \label{Sec2}

For $\alpha>0$, we define the fractional kernel
$$\kappa_{\alpha}(t)=\begin{cases}
	\dfrac{1}{\Gamma(\alpha)t^{1-\alpha}} \quad & t>0,\\
	0 & t\leq 0.
\end{cases}$$
The left- and right-sided Riemann--Liouville fractional integrals of order $\alpha>0$ are defined, respectively, by convolution with $\kappa_\alpha \in L^1(0,T)$, as follows:
\begin{align*}
	(I^{\alpha}_{0,t}g)(t) &:= \int_{0}^{t}\kappa_{\alpha}(t-s)g(s)\,\mathrm{d}s, \\
	(I^{\alpha}_{t,T}g)(t) &:= \int_{t}^{T}\kappa_{\alpha}(s-t)g(s)\,\mathrm{d}s,
\end{align*}
if the right-hand side makes sense. Using the properties of the convolution, we infer that \cite{jin2021fractional}:
\begin{lemma}\label{Continuity of fractional integrals}
	Let $\alpha>0$ and $1\le p\le \infty$. Then $I^{\alpha}_{0,t}$ is a bounded linear operator on $L^{p}(0,T;H)$ that satisfies
	\begin{equation*}
		\|I^{\alpha}_{0,t}g\|_{L^{p}(0,T;H)}\leq \frac{T^{\alpha}}{\Gamma(\alpha+1)}\|g\|_{L^{p}(0,T;H)} \quad \text{for all } g\in L^{p}(0,T;H).
	\end{equation*}
	It is also bounded from $W^{1,1}(0,T;H)$ into itself.
\end{lemma}
A similar result is true for the right-sided integral $I^{\alpha}_{t,T}$.

Now, we recall the definitions of the Caputo and Riemann--Liouville fractional derivatives.
\begin{itemize}
	\item The left- and right-sided Caputo fractional derivatives of order $\alpha\in(0,1)$ are defined, respectively, by
	\begin{equation*}
		\partial^{\alpha}_{0,t}g(t)=(I^{1-\alpha}_{0,t}g^{\prime})(t) \quad\mbox{and}\quad \partial^{\alpha}_{t,T}g(t)=-(I^{1-\alpha}_{t,T}g^{\prime})(t)
	\end{equation*}
	whenever the right-hand sides make sense. In particular, by Lemma \ref{Continuity of fractional integrals}, if $g\in W^{1,1}(0,T;H)$, then $\partial^{\alpha}_{0,t}g$ and $\partial^{\alpha}_{t,T}g$ are well defined and belong to $L^1(0,T;H)$.
	
	\item The left- and right-sided Riemann--Liouville fractional derivatives of order $\alpha\in(0,1)$ are defined, respectively, by
	\begin{equation*}
		D^{\alpha}_{0,t}g(t)=\frac{\mathrm{d}}{\mathrm{d} t}(I^{1-\alpha}_{0,t}g)(t) \quad\mbox{and}\quad D^{\alpha}_{t,T}g(t)=-\frac{\mathrm{d}}{\mathrm{d} t}(I^{1-\alpha}_{t,T}g)(t)
	\end{equation*}
	whenever the right-hand sides make sense. Moreover, by Lemma \ref{Continuity of fractional integrals}, if $g\in W^{1,1}(0,T;H)$, then $D^{\alpha}_{0,t}g$ and $D^{\alpha}_{t,T}g$ exist and belong to $L^1(0,T;H)$.
\end{itemize}

We recall the two-parameter Mittag–Leffler function, given by
\begin{equation*}\label{MLdef}
	E_{\alpha,\beta}(z)=\sum_{k=0}^{\infty}\frac{z^k}{\Gamma(\alpha k+\beta)} \qquad \forall z\in\mathbb{C}.
\end{equation*}
We refer to \cite{podlubny99} and \cite{gorenflo2020} for more details.

We recall that $f:[0,\infty)\rightarrow\mathbb{R}$ is completely monotone if it has derivatives of all orders that satisfy
$$
(-1)^n f^{(n)}(t) \geq 0 \quad \text { for all } t>0,\quad n=0,1,2, \ldots
$$
For $\alpha\in (0,1]$, the function $E_{\alpha,1}(-t)$ is completely monotone for $t\ge 0$; see \cite{Po48}.
\begin{lemma}[see \cite{Sc96}]\label{lmcm}
	If $\alpha \in (0,1]$ and $\beta \ge \alpha$, the function $E_{\alpha, \beta}(-t)$ is completely monotone for $t\ge 0$. In particular 
	\begin{align} \label{bounds of ML}
		E_{\alpha,\beta}(0)=\frac{1}{\Gamma(\beta)}\quad\text{and}\quad 0<E_{\alpha,\beta}(-t)< \frac{1}{\Gamma(\beta)},\quad \forall t> 0.
	\end{align}
\end{lemma}

We will use the asymptotics near $\infty$ of the Mittag--Leffler function.
\begin{lemma}[see \cite{podlubny99}]
	Let $\alpha\in (0,1)$ and $\beta \in \mathbb{R}$ be arbitrary. Let $\nu$ be such that $\nu\in (\frac{\pi \alpha}{2},\pi \alpha)$. Then, for any $p\in \mathbb{N}$,
	\begin{equation*}\label{asymptotic expansions}
		E_{\alpha, \beta}(z)=-\sum_{k=1}^p\frac{1}{\Gamma(\beta-\alpha k)}\frac{1}{z^k} + \mathcal{O}\left(\frac{1}{|z|^{1+p}} \right), \; |z|\to \infty, \; \nu \leq |\arg (z)| \leq \pi;
	\end{equation*}
	There exists a constant $C_0=C_0(\alpha, \beta, \nu)>0$ such that
	\begin{equation}\label{boundedness M-L}
		\left|E_{\alpha, \beta}(z)\right| \leq \frac{C_0}{1+|z|}, \qquad \nu \leq |\arg (z)| \leq \pi.
	\end{equation}
\end{lemma}
\begin{corollary}
	Let $\alpha\in (0,1)$. Then, for all sufficiently large $t>0$:
	\begin{equation}
		E_{\alpha, 1}(-t)=\frac{1}{\Gamma(1-\alpha)t} + \mathcal{O}\left(\frac{1}{t^{2}} \right) \label{asymptotic expansions1}.
	\end{equation}
\end{corollary}
\begin{lemma}[see \cite{jin2021fractional}]
	Let $\alpha\in (0,1)$ and $\lambda\in\mathbb{R}$. Then
	\begin{align}
		\frac{\mathrm{d}}{\mathrm{d} t} E_{\alpha,1}(-\lambda t^\alpha)=-\lambda t^{\alpha-1}E_{\alpha, \alpha}(-\lambda t^{\alpha}),\quad t>0. \label{Der_formula}
	\end{align}
\end{lemma}

For $\mu, \rho\in\mathbb{R}$ with $\rho>-1$, the Wright function $W_{\rho,\mu}$ is defined by
\begin{equation*}
	W_{\rho,\mu}(z)=\sum_{k=0}^{\infty}\frac{z^k}{k!\Gamma(k\rho+\mu)},\quad z\in\mathbb{C}.
\end{equation*}
For $\alpha\in (0,1)$, let $M_\alpha$ be the M-Wright function defined by
\begin{align} \label{M-Wright function}
	M_\alpha(\theta)=W_{-\alpha,1-\alpha}(-\theta),
	\qquad \theta\geq 0. 
\end{align}
We use the following standard properties of the M-Wright
function (see Lemma 3.5 in \cite{jin2021fractional} and Formula (4.7) in \cite{mainardi2010m}):
\begin{equation}\label{eq:M-Wright-moments}
	M_\alpha(\theta)\geq 0,\qquad 
	\int_0^\infty \theta^\delta M_\alpha(\theta)\,\mathrm{d}\theta
	=\frac{\Gamma(\delta+1)}{\Gamma(\alpha \delta+1)},
	\quad \delta>-1.
\end{equation}
In particular,
\[
\int_0^\infty M_\alpha(\theta)\,\mathrm{d}\theta=1,
\qquad
\int_0^\infty\theta M_\alpha(\theta)\,\mathrm{d}\theta
=\frac{1}{\Gamma(\alpha+1)}.
\]
The moment identity yields the scalar formula (see Proposition 3.3, Formula 3.30 in \cite{jin2021fractional})
\begin{equation}\label{eq:scalar-S-Wright}
	\int_0^\infty M_\alpha(\theta)e^{-r\theta}\,\mathrm{d}\theta
	=E_{\alpha,1}(-r),\qquad r\geq 0.
\end{equation}
By differentiating the formula \eqref{eq:scalar-S-Wright}, we obtain
\begin{equation}\label{eq:scalar-P-Wright}
	\alpha\int_0^\infty\theta M_\alpha(\theta)
	e^{-r\theta}\,\mathrm{d}\theta
	=E_{\alpha,\alpha}(-r),\qquad r\geq 0.
\end{equation}

\section{Well-posedness and Null controllability}\label{Sec3}

Using the spectral approach, we formally obtain the following representation of the solution:
\begin{equation}\label{solution formula}
	\begin{split}
		y(t)=\mathcal{S}_\alpha(t)y_0+\int_0^t\mathcal{P}_\alpha(t-s)Bu(s)\,\mathrm{d}s.
	\end{split}
\end{equation}
Here, the operators $\mathcal{S}_\alpha(t)$ and $\mathcal{P}_\alpha(t)$ are defined by
\begin{align}
	\mathcal{S}_\alpha(t)(\cdot)
	&:=\sum_{n=0}^{\infty}\langle \cdot,e_n\rangle_H
	E_{\alpha,1}(-\lambda_n t^\alpha)e_n,\\
	\mathcal{P}_\alpha(t)(\cdot)
	&:=t^{\alpha-1}\sum_{n=0}^{\infty}\langle \cdot,e_n\rangle_H
	E_{\alpha,\alpha}(-\lambda_n t^\alpha)e_n, \label{Operator_P}
\end{align}
where $E_{\alpha,\beta}$ denotes the Mittag--Leffler function.
In the context of controllability, however, we do not necessarily need to rely on the explicit solution formula. Instead, our main concern is to ensure that the control operator is admissible, so that the associated observability inequality is well-defined.

More precisely, we say that $B$ is an admissible control operator if there exists a constant $C>0$ such that
\begin{align}
	\int_0^T\|B^*\mathcal{P}_\alpha(T-s)z\|_U\,\mathrm{d}s
	\leq C\|z\|_H,
	\qquad \forall z\in\mathcal{D}(A).
	\label{Admissibility_condition}
\end{align}
In our setting, since $B\in\mathcal{L}(U,H)$ is bounded, the above admissibility condition is automatically satisfied.

Moreover, using the self-adjointness of $A$ and the corresponding spectral representations of $\mathcal{S}_\alpha(t)$ and $\mathcal{P}_\alpha(t)$, we formally obtain, for $t\in[0,T]$, $y_0,z\in H$, and $u\in L^\infty(0,T;U)$,
\begin{equation*}
	\begin{aligned}
		\langle y(t),z\rangle_H
		&=\langle y_0,\mathcal{S}_\alpha(t)z\rangle_H
		+\int_0^t\langle u(s),B^*\mathcal{P}_\alpha(t-s)z\rangle_U\,\mathrm{d}s.
	\end{aligned}
\end{equation*}
This duality relation motivates the following definition, which is more natural and convenient in the context of controllability.
\begin{definition}
	Let $\alpha\in(0,1)$, $T>0$, $y_0\in H$ and $u\in L^{\infty}(0,T;U)$. A solution of the
	Cauchy problem \eqref{sys:frac time} is a function $y\in C([0, T];H)$ such that
	\begin{align} \label{duality_relation}
		\left\langle y(t), z \right\rangle_{H} = \left\langle y_0, \mathcal{S}_\alpha (t)z \right\rangle_{H}+\int_{0}^{t}\left\langle u(s), B^{*}\mathcal{P}_\alpha (t-s)z \right\rangle_{U}\mathrm{d} s,\qquad \forall t\in [0,T], \forall z \in H.
	\end{align}
\end{definition}
\begin{remark}
	In our setting, where \(B\in\mathcal L(U,H)\), the duality relation \eqref{duality_relation} is equivalent to the solution formula \eqref{solution formula}. Note also that the integral term in \eqref{duality_relation} is of order $O(t^\alpha)$ as
	$t\to 0^+$ and hence vanishes at $t=0$ by continuity (see \eqref{bounded_P}).
\end{remark}
\subsection{\textbf{Well-posedness}}
We establish well-posedness and regularity results for the forward and adjoint problems.
\begin{lemma} \label{lm:operato_solution}
	The following properties hold:
	\begin{enumerate}
		\item For every $t\geq0$, $\mathcal S_\alpha(t)$ is a bounded
		linear self-adjoint operator on $H$ and
		\begin{align}\label{bounded_S}
			\|\mathcal S_\alpha(t)\|_{\mathcal L(H)}\leq 1,
			\qquad
			\mathcal S_\alpha(0)=I.
		\end{align}
		Moreover, the mapping
		\[
		[0,\infty)\ni t\longmapsto \mathcal S_\alpha(t)x\in H
		\]
		is continuous for every $x\in H$. 
		
		\item For every $t>0$, $\mathcal P_\alpha(t)$ is a bounded
		linear self-adjoint operator on $H$, and
		\begin{align}\label{bounded_P}
			\|\mathcal P_\alpha(t)\|_{\mathcal L(H)}
			\leq \frac{t^{\alpha-1}}{\Gamma(\alpha)}.
		\end{align}
		In particular, $\mathcal P_\alpha$ is locally integrable
		in the operator norm on $(0,\infty)$, since
		\[
		\int_0^T
		\|\mathcal P_\alpha(t)\|_{\mathcal L(H)}\,\mathrm{d}t
		\leq \frac{T^\alpha}{\Gamma(\alpha+1)},
		\qquad T>0.
		\]
		Moreover, the mapping
		\[
		(0,\infty)\ni t\longmapsto
		\mathcal P_\alpha(t)x\in H
		\]
		is continuous for every $x\in H$. 
		\item For every $t>0$ and $x\in H$, $\mathcal{S}_\alpha(t)x\in \mathcal{D}(A)$, $\mathcal{P}_\alpha(t)x\in \mathcal{D}(A)$, and
		\[
		\|A\mathcal S_\alpha(t)\|_{\mathcal L(H)}
		\leq \frac{C_0}{t^\alpha}, \qquad \|A\mathcal P_\alpha(t)\|_{\mathcal L(H)}
		\leq \frac{C_0}{t},
		\]
		where $C_0$ is the constant from \eqref{boundedness M-L}.
	\end{enumerate}
\end{lemma}
\begin{proof}
	
	1. Let $x\in H$. By Parseval's identity and the bound
	$0<E_{\alpha,1}(-r)\le 1$ for $r\geq0$ (see \eqref{bounds of ML}), we have
	\[
	\|\mathcal S_\alpha(t)x\|_H^2
	=\sum_{n=0}^\infty |\langle x,e_n\rangle_H|^2
	E_{\alpha,1}(-\lambda_nt^\alpha)^2
	\leq \|x\|_H^2.
	\]
	Thus, $\mathcal S_\alpha(t)$ is bounded with
	$\|\mathcal S_\alpha(t)\|_{\mathcal L(H)}\leq1$.
	Moreover, its self-adjointness follows from its diagonal
	representation in the orthonormal basis $(e_n)_{n\in\mathbb{N}}$,
	since its diagonal coefficients are real. Since
	$E_{\alpha,1}(0)=1$, we also have $\mathcal S_\alpha(0)=I$.\\
	Furthermore, for every $x\in H$, the series defining
	$\mathcal S_\alpha(t)x$ converges uniformly in $H$ with
	respect to $t\geq0$, since
	\[
	\sup_{t\geq0}
	\left\|\sum_{n>N}\langle x,e_n\rangle_H
	E_{\alpha,1}(-\lambda_nt^\alpha)e_n\right\|_H
	\leq
	\left(\sum_{n>N}|\langle x,e_n\rangle_H|^2\right)^{1/2}
	\longrightarrow0\quad\text{as}\; N\to\infty.
	\]
	The continuity of $E_{\alpha,1}$ therefore implies that
	$t\mapsto\mathcal S_\alpha(t)x$ is continuous on $[0,\infty)$.
	
	2. Similarly, using
	$0< E_{\alpha,\alpha}(-r)\leq \frac{1}{\Gamma(\alpha)}$ for $r\ge 0$ (see \eqref{bounds of ML}),
	we obtain
	\[
	\|\mathcal P_\alpha(t)x\|_H^2
	\leq \frac{t^{2\alpha-2}}{\Gamma(\alpha)^2}\|x\|_H^2.
	\]
	Consequently, $\mathcal P_\alpha(t)$ is bounded and
	self-adjoint, and
	\[
	\|\mathcal P_\alpha(t)\|_{\mathcal L(H)}
	\leq\frac{t^{\alpha-1}}{\Gamma(\alpha)}.
	\]
	In particular,
	\[
	\int_0^T\|\mathcal P_\alpha(t)\|_{\mathcal L(H)}\,\d t
	\leq\frac{T^\alpha}{\Gamma(\alpha+1)}.
	\]
	Moreover, for every compact interval $K=[a,b]\subset(0,\infty)$,
	\[
	\begin{aligned}
		&\sup_{t\in K}
		\left\|\sum_{n>N}t^{\alpha-1}
		\langle x,e_n\rangle_H E_{\alpha,\alpha}(-\lambda_nt^\alpha)e_n
		\right\|_H\leq
		\frac{a^{\alpha-1}}{\Gamma(\alpha)}
		\left(\sum_{n>N}|\langle x,e_n\rangle_H|^2\right)^{1/2}
		\longrightarrow0\quad\text{as}\; N\to\infty.
	\end{aligned}
	\]
	Hence, the continuity of $E_{\alpha,\alpha}$ implies that
	$t\mapsto\mathcal P_\alpha(t)x$ is continuous on $(0,\infty)$.
	
	3. 
	Finally, using \eqref{boundedness M-L}, we obtain
	\[
	\sup_{r\geq0}rE_{\alpha,1}(-r)\le C_0 \quad\mbox{and}\quad
	\sup_{r\geq0}rE_{\alpha,\alpha}(-r)
	\le C_0.
	\]
	Consequently, by Parseval's identity,
	\[
	\begin{aligned}
		\|A\mathcal S_\alpha(t)x\|_H^2
		&=\sum_{n=0}^\infty |\langle x,e_n\rangle_H|^2
		\lambda_n^2E_{\alpha,1}(-\lambda_nt^\alpha)^2\\
		&\leq\frac{C_0^2}{t^{2\alpha}}\|x\|_H^2,
	\end{aligned}
	\]
	and similarly,
	\[
	\begin{aligned}
		\|A\mathcal P_\alpha(t)x\|_H^2
		&=t^{2\alpha-2}\sum_{n=0}^\infty
		|\langle x,e_n\rangle_H|^2
		\lambda_n^2E_{\alpha,\alpha}(-\lambda_nt^\alpha)^2\\
		&\leq\frac{C_0^2}{t^2}\|x\|_H^2.
	\end{aligned}
	\]
	These estimates show that both $\mathcal S_\alpha(t)x$
	and $\mathcal P_\alpha(t)x$ belong to $\mathcal D(A)$,
	and establish the asserted bounds.\\
	This completes the proof.
\end{proof}
\begin{proposition} \label{FP}
	Let $\alpha\in(0,1)$, $T>0$, $y_0\in H$ and $u\in L^{\infty}(0,T;U)$. Then, there exists a unique solution $y \in C([0,T];H)$ of the
	Cauchy problem \eqref{sys:frac time}. 
	Moreover, 
	\begin{align}
		\|y\|_{C([0, T] ; H)} \leq \left\|y_0\right\|_H+\|B\|_{\mathcal{L}(U,H)}\frac{T^\alpha}{\Gamma(\alpha+1)}\|u\|_{L^{\infty}(0, T ; U)}. \label{Ener_Esti}
	\end{align}
\end{proposition}
\begin{proof}
	Let \(\alpha\in(0,1)\), \(T>0\), \(y_0\in H\), and \(u\in L^\infty(0,T;U)\). Since \(B\in\mathcal{L}(U,H)\), the admissibility condition \eqref{Admissibility_condition}, which extends to every \(z\in H\) by a density argument, ensures that, for every \(t\in(0,T]\), the linear functional 
	\[
	\begin{aligned}
		H&\longrightarrow \mathbb{R},\\
		z &\longmapsto
		\left\langle y_0, \mathcal{S}_\alpha (t)z\right\rangle_{H}+\int_{0}^{t}\left\langle u(s), B^{*}\mathcal{P}_\alpha (t-s)z \right\rangle_{U}\mathrm{d} s
	\end{aligned}
	\]
	is continuous on \(H\). Consequently, by the Riesz representation theorem, there exists a unique element \(y_t\in H\) such that
	\begin{align}
		\left\langle y_t, z\right\rangle_{H}
		=\left\langle y_0, \mathcal{S}_\alpha (t)z\right\rangle_{H}+\int_{0}^{t}\left\langle u(s), B^{*}\mathcal{P}_\alpha (t-s)z \right\rangle_{U}\mathrm{d} s, \quad \forall z\in H. \label{dr}
	\end{align}
	This shows the uniqueness of the solution to the Cauchy problem \eqref{sys:frac time} satisfying \eqref{duality_relation}, which is given by 
	\begin{align*}
		y(t)=y_t,\quad \forall t\in [0,T].
	\end{align*}
	Using \eqref{bounded_S} and \eqref{bounded_P}, we obtain
	\begin{align}
		\|y(t)\|_H=&\sup_{\|z\|_H\le 1}|\left\langle y_t, z\right\rangle_{H}| \nonumber\\
		\le & \|y_0\|_H+\|B\|_{\mathcal{L}(U,H)}\frac{t^\alpha}{\Gamma(\alpha+1)}\|u\|_{L^{\infty}(0, T ; U)}. \label{Ener_Esti_L}
	\end{align}
	Moreover, since $B\in\mathcal{L}(U,H)$, it follows from \eqref{dr} that
	\begin{align*}
		y(t)=\mathcal{S}_\alpha(t)y_0+\int_0^t\mathcal{P}_\alpha(t-s)Bu(s)\,\mathrm{d}s,\quad \forall t\in [0,T]
	\end{align*}
	We now show that \(y\in C([0,T];H)\). Since the mapping
	\[
	[0,\infty)\ni t\longmapsto \mathcal S_\alpha(t)y_0\in H
	\]
	is continuous, it remains to prove the continuity of the integral term. To this end, we extend \(Bu\) and \(\mathcal P_\alpha\) by zero outside \((0,T)\), and denote their extensions by \(\textbf{Bu}\) and \(\textbf{P}_\alpha\), respectively. Then, for every \(t\in[0,T]\), we can write
	\[
	\int_0^t\mathcal P_\alpha(t-s)Bu(s)\,\mathrm{d}s
	=\int_{\mathbb R}\textbf{P}_\alpha(t-s)\textbf{Bu}(s)\,\mathrm{d}s.
	\]
	Consequently, for every \(h\in\mathbb R\) such that $t+h\in[0,T]$, we have
	\[
	\begin{aligned}
		&\left\|\int_0^{t+h}\mathcal P_\alpha(t+h-s)Bu(s)\,\mathrm{d}s
		-\int_0^t\mathcal P_\alpha(t-s)Bu(s)\,\mathrm{d}s\right\|_H\\
		&\quad\leq \|B\|_{\mathcal{L}(U,H)}\|u\|_{L^\infty(0,T;U)}
		\int_{\mathbb R}
		\|\textbf{P}_\alpha(t+h-s)-\textbf{P}_\alpha(t-s)\|_{\mathcal L(H)}\,\mathrm{d}s\\
		&\quad\leq \|B\|_{\mathcal{L}(U,H)}\|u\|_{L^\infty(0,T;U)}
		\int_{\mathbb R}
		\|\textbf{P}_\alpha(r+h)-\textbf{P}_\alpha(r)\|_{\mathcal L(H)}\,\d r.
	\end{aligned}
	\]
	Since \(\textbf{P}_\alpha\in L^1(\mathbb R;\mathcal L(H))\), the continuity of translations in \(L^1(\mathbb R;\mathcal L(H))\) yields
	\[
	\lim_{h\to0}
	\int_{\mathbb R}
	\|\textbf{P}_\alpha(r+h)-\textbf{P}_\alpha(r)\|_{\mathcal L(H)}\,\d r=0.
	\]
	Therefore,
	\[
	t\longmapsto\int_0^t\mathcal P_\alpha(t-s)Bu(s)\,\mathrm{d}s
	\]
	is continuous from \([0,T]\) into \(H\). Hence $y\in C([0,T];H)$ and the estimate \eqref{Ener_Esti} follows directly from \eqref{Ener_Esti_L}.
\end{proof}
Next, we consider the adjoint backward problem
\begin{equation}\label{sys:adj}  
	\begin{cases}
		D^{\alpha}_{t,T} z + A z =0,& 0<t<T,\\
		I^{1-\alpha}_{t,T} z|_{t=T}=z_T,
	\end{cases}
\end{equation}
where $D^{\alpha}_{t,T}$ (resp. $I^{1-\alpha}_{t,T}$) is the right-sided Riemann–Liouville fractional derivative of order $\alpha$ (resp. the right-sided Riemann–Liouville fractional integral of order $1-\alpha$), as defined in Section \ref{Sec2}. Moreover, $I^{1-\alpha}_{t,T} z|_{t=T}$ means the left limit of $I^{1-\alpha}_{t,T} z$ as $t\to T.$

Regarding the well-posedness of the adjoint system \eqref{sys:adj}, the following result holds:
\begin{proposition}
	Let $\alpha\in (0,1)$, $T>0$ and $z_T\in H$. The adjoint problem \eqref{sys:adj} possesses a unique solution $z\in C([0,T);H)\cap L^1(0, T;H)$ given by
	\begin{align}
		z(t)=\mathcal{P}_\alpha(T-t)z_T. \label{sol:zsum}
	\end{align}
	Moreover
	\begin{align}
		I^{1-\alpha}_{t,T} z(t)=\mathcal{S}_\alpha(T-t)z_T.\label{sol:zsumrev}
	\end{align}
\end{proposition}
\begin{proof}
	The existence and uniqueness of the solution, as well as the representation formulas \eqref{sol:zsum} and \eqref{sol:zsumrev} can be derived as in \cite[Proposition 4.1]{fujishiro2014}. The regularity of the solution follows directly from the second assertion of Lemma \eqref{lm:operato_solution}.
\end{proof}

\subsection{\textbf{Null controllability}}
Now, we recall some $L^\infty$-controllability definitions that will be used rather than classical $L^2$-controls.
\begin{definition} 
	The system \eqref{sys:frac time} is said to be terminal $L^\infty$-null controllable in $H$ at time $T$ with control cost $\mathcal{C}_{null}>0$ if for each $y_0\in H$, there is a control function $u\in L^\infty(0,T;U)$ such that
	\begin{equation}\label{est:connull}
		\|u\|_{L^\infty(0,T;U)}\leq \mathcal{C}_{null}\|y_0\|_{H},
	\end{equation}
	and the associated solution of \eqref{sys:frac time} satisfies
	$y(T)=0.$
\end{definition}
The aforementioned controllability concept has a dual interpretation as an observability inequality of the adjoint problem \eqref{sys:adj}.
\begin{definition} 
	The system \eqref{sys:adj} is said to be $L^1$-null observable in $H$ with observability cost $\mathcal{C}_{ob}>0$ if for each $z_T\in H$ the following observability inequality holds
	\begin{equation}\label{est:obs}
		\left\|I^{1-\alpha}_{t,T} z(0) \right\|_{H}\leq \mathcal{C}_{ob}\int_0^T\|B^{*}z(t)\|_U\mathrm{d} t,
	\end{equation}
	where $z$ is the solution of the system \eqref{sys:adj}.
	
\end{definition}
For simplicity, we will say shortly that a system is null controllable or null observable instead of $L^\infty$-null controllable or $L^1$-null observable.

\begin{remark}
	The observability inequality \eqref{est:obs} can be rewritten as follows:
	\begin{equation}\label{est:obs_o}
		\left\|\mathcal{S}_\alpha(T)z_T \right\|_{H}\leq \mathcal{C}_{ob}\int_0^T\|B^{*}\mathcal{P}_\alpha(t)z_T\|_U\mathrm{d} t,\quad z_T\in H.
	\end{equation}
\end{remark}
Then, we state the duality between controllability and observability in the fractional setting. 
\begin{proposition} \label{Pr: obser_null cont}
	The system \eqref{sys:frac time} is null controllable if and only if the adjoint problem \eqref{sys:adj} is null observable. Furthermore, the optimal controllability and observability costs coincide, i.e., $\mathcal{C}_{null}=\mathcal{C}_{ob}$.
\end{proposition}
\begin{proof}
	Let us suppose that \eqref{sys:frac time} is null controllable. Then, for every initial state $y_0\in H$, there exists a control $u\in L^\infty(0,T;U)$ such that the corresponding solution satisfies $y(T)=0$ and the estimate \eqref{est:connull} holds. Then, the duality relation \eqref{duality_relation} yields that 
	\begin{align*}
		\left\langle y_0, \mathcal{S}_\alpha (T)z_T\right\rangle_{H}&=-\int_{0}^{T}\left\langle u(s), B^{*}\mathcal{P}_\alpha (T-s)z_T\right\rangle_{U}\mathrm{d} s.
	\end{align*}
	Using the Cauchy–Schwarz inequality together with \eqref{est:connull}, for all $z_T\in H$ we obtain 
	\begin{align*}
		\|\mathcal{S}_\alpha (T)z_T\|_{H}&=\sup_{\|y_{0}\|_H\leq 1}\left|\left\langle y_0, \mathcal{S}_\alpha (T)z_T\right\rangle_{H}\right|\\
		&\leq \mathcal{C}_{null}\int_0^T\|B^{*}\mathcal{P}_\alpha(t)z_T\|_U\mathrm{d} t.
	\end{align*}
	This shows the observability inequality \eqref{est:obs_o} with $\mathcal{C}_{ob}\leq \mathcal{C}_{null}$.	
	Conversely, let us suppose that the observability inequality \eqref{est:obs_o} is satisfied.
	We consider the following linear subspace $\mathcal{Z}$ of $L^{1}(0,T;U)$:
	\begin{equation*}
		\mathcal{Z}:=\left\{B^{*}\mathcal{P}_\alpha(T-\cdot)z_T,\quad z_{T}\in H\right\},
	\end{equation*}
	and the linear functional $\Phi$ on $\mathcal{Z}$ defined by
	\begin{equation*}
		\Phi(B^{*}\mathcal{P}_\alpha(T-\cdot)z_T):=-\left\langle y_{0}, \mathcal{S}_\alpha (T)z_T \right\rangle_{H}.
	\end{equation*}
	Using the observability inequality \eqref{est:obs}, we obtain that $\Phi$ is well defined and bounded on $\mathcal{Z}$ with norm satisfying $$\|\Phi\|_{\mathcal{Z}^{\prime}}\leq \mathcal{C}_{ob}\|y_{0}\|_{H}.$$
	Then, by the Hahn–Banach Extension Theorem, we can extend $\Phi$ to a bounded linear functional $\widetilde{\Phi}$ on $L^{1}(0,T;U)$ having the same norm. The Riesz Representation Theorem yields the existence of $u\in L^{\infty}(0,T;U)$ such that for any $v\in L^{1}(0,T;U)$,
	\begin{equation*}
		\widetilde{\Phi}(v)=\int_{0}^{T}\left\langle u(s), v(s) \right\rangle_{U} \mathrm{d} s,
	\end{equation*}
	implying that
	\begin{equation*}
		-\left\langle y_{0}, \mathcal{S}_\alpha (T)z_T \right\rangle_{H}=\displaystyle\int_{0}^{T}\left\langle u(s), B^{*}\mathcal{P}_\alpha(T-s)z_T \right\rangle_{U} \mathrm{d} s,
	\end{equation*}
	which, combined with \eqref{duality_relation}, yields that the control $u$ satisfies
	\[\left\langle y(T),z_T\right\rangle_{H}=0 \qquad \forall z_T\in H.\]
	This shows that the solution satisfies $y(T)=0$. Finally, according to the Riesz Representation Theorem, we have
	\begin{equation*}
		\|u\|_{L^\infty(0,T;U)}=\|\widetilde{\Phi}\|_{(L^1(0,T;U))^{\prime}}=\|\Phi\|_{\mathcal{Z}^{\prime}}\leq \mathcal{C}_{ob}\|y_0\|_{H},
	\end{equation*}
	showing that the solution can be controlled at a cost $\mathcal{C}_{null}\leq \mathcal{C}_{ob}$.
\end{proof}

\begin{remark}
	In the finite-dimensional setting, where \(H=\mathbb{R}^n\) and \(U=\mathbb{R}^m\), terminal null controllability of the system \eqref{sys:frac time} follows from exact controllability, which is characterized by the classical Kalman rank condition (see \cite{Buedo20}):
	\[
	\operatorname{rank}[B\; AB\; \cdots \; A^{n-1}B]=n.
	\]
\end{remark}

\section{Main results}\label{Sec4}
\subsection{\textbf{Semigroup criterion for the lack of null controllability}}
Since \(A\) is a positive self-adjoint operator, the Lumer–Phillips theorem ensures that \(-A\) generates a \(C_0\)-semigroup of contractions, which will be denoted throughout by \((e^{-tA})_{t\geq 0}\). To derive a semigroup-based criterion for the lack of null controllability of the system \eqref{sys:frac time}, our idea is to replace the operator \(\mathcal{P}_\alpha\) defined in \eqref{Operator_P} with its representation in terms of the semigroup generated by \(-A\):
\begin{lemma}
	For every $t>0$, the operator $\mathcal{P}_\alpha(t)$ admits the following integral representation:
	\begin{equation}\label{eq:P-Wright}
		\mathcal{P}_\alpha(t)x
		=\alpha t^{\alpha-1}\int_0^\infty
		\theta M_\alpha(\theta)e^{-t^\alpha\theta A}x\,\mathrm{d}\theta,
		\qquad x\in H,
	\end{equation}
	where $M_\alpha$ is the M-Wright function defined in \eqref{M-Wright function}.
\end{lemma}
\begin{proof}
	We recall that, for every $x\in H$ and $s\geq 0$,
	\[
	e^{-sA}x
	=\sum_{n=0}^\infty e^{-s\lambda_n}
	\langle x,e_n\rangle_H e_n.
	\]
	For $x\in H$, define the integral
	\[
	\widetilde{\mathcal{P}}_\alpha(t)x
	:=\alpha t^{\alpha-1}
	\int_0^\infty\theta M_\alpha(\theta)
	e^{-t^\alpha\theta A}x\,\mathrm{d}\theta.
	\]
	This is a well-defined Bochner integral by virtue of \eqref{eq:M-Wright-moments}, since 
	\[
	\begin{aligned}
		\alpha t^{\alpha-1}
		\int_0^\infty\theta M_\alpha(\theta)
		\|e^{-t^\alpha\theta A}x\|_H\,\mathrm{d}\theta\leq&
		\alpha t^{\alpha-1}\|x\|_H
		\int_0^\infty\theta M_\alpha(\theta)\,\mathrm{d}\theta\\
		=&\frac{t^{\alpha-1}}{\Gamma(\alpha)}\|x\|_H.
	\end{aligned}
	\]
	Using \eqref{eq:scalar-P-Wright}, we find
	\[
	\begin{aligned}
		\langle\widetilde{\mathcal{P}}_\alpha(t)x,e_n\rangle_H
		&=\alpha t^{\alpha-1}
		\int_0^\infty\theta M_\alpha(\theta)
		e^{-t^\alpha\theta\lambda_n}\,\mathrm{d}\theta\,
		\langle x,e_n\rangle_H\\
		&=t^{\alpha-1}E_{\alpha,\alpha}
		(-t^\alpha\lambda_n)\langle x,e_n\rangle_H.
	\end{aligned}
	\]
	Therefore, by the spectral definition of
	$\mathcal{P}_\alpha(t)$,
	\[
	\widetilde{\mathcal{P}}_\alpha(t)x
	=\sum_{n=0}^\infty
	t^{\alpha-1}E_{\alpha,\alpha}(-t^\alpha\lambda_n)
	\langle x,e_n\rangle_H e_n
	=\mathcal{P}_\alpha(t)x.
	\]
	This proves \eqref{eq:P-Wright}.
\end{proof}
Using \eqref{eq:P-Wright}, the observability inequality \eqref{est:obs_o} then yields the following estimate:
\begin{equation}\label{est:obs_P-Wright}
	\left\|\mathcal{S}_\alpha(T)z_T \right\|_{H}\leq \alpha\mathcal{C}_{ob}\int_0^T \int_0^\infty t^{\alpha-1}\theta M_\alpha(\theta) \|B^{*}e^{-t^\alpha\theta A} z_T\|_U\mathrm{d} \theta
	\mathrm{d} t,\quad z_T\in H.
\end{equation}
A semigroup criterion for the lack of null controllability is given by Hypothesis \HypH. 
\begin{theorem}\label{thmnc}
	Let $0<\alpha<1$ and assume that Hypothesis \HypH holds. Then the system \eqref{sys:frac time} is not null controllable in $H$ at time $T>0$ by controls $u\in L^\infty(0,T;U)$.
\end{theorem}
\begin{proof} Assume that \eqref{sys:frac time} is null controllable in $H$ at time $T>0$ by controls $u\in L^\infty(0,T;U)$, then \eqref{est:obs_P-Wright} holds.
	Choose an orthonormal sequence $(v_k)_{k\in\mathbb{N}}$ in $E\cap \mathcal{D}(A)$.
	It follows that
	\begin{equation*}
		\left\|\mathcal{S}_\alpha(T)A v_k \right\|_{H}\leq \alpha\mathcal{C}_{ob}\int_0^T \int_0^\infty t^{\alpha-1}\theta M_\alpha(\theta) \|B^{*}e^{-t^\alpha\theta A} A v_k\|_U\mathrm{d} \theta
		\mathrm{d} t,\quad k\in \mathbb{N}.
	\end{equation*}
	Since $(v_k)\subset\mathcal{D}(A)$, \(\mathcal{S}_\alpha(T)\) and \(A\) commute, and \(e^{-t^\alpha\theta A}\) and \(A\) commute on \(\mathcal{D}(A)\), then
	\begin{equation}\label{est:obs_P-Wright_se}
		\left\|A\mathcal{S}_\alpha(T)v_k \right\|_{H}\leq \alpha\mathcal{C}_{ob}\int_0^T \int_0^\infty t^{\alpha-1}\theta M_\alpha(\theta) \|B^{*}Ae^{-t^\alpha\theta A}v_k\|_U\mathrm{d} \theta
		\mathrm{d} t,\quad k\in \mathbb{N}.
	\end{equation}
	Let us analyze the left-hand side of \eqref{est:obs_P-Wright_se}. We have the following identity
	\begin{align*}
		A\mathcal{S}_\alpha(T) v_k &=\sum_{n=0}^{\infty}\left\langle v_k, e_n\right\rangle \lambda_nE_{\alpha, 1}\left(-\lambda_n T^\alpha\right)e_n.
	\end{align*}
	It follows from the asymptotic expansion \eqref{asymptotic expansions1} that
	\[
	\lambda_n E_{\alpha,1}(-\lambda_n T^\alpha)
	\longrightarrow
	\frac{1}{\Gamma(1-\alpha)T^\alpha}
	=:c_{\alpha,T},
	\qquad n\to\infty.
	\]
	This shows that the diagonal coefficients of the operator \(A\mathcal{S}_\alpha(T)-c_{\alpha,T}I\) tend to $0$ as $n\to \infty$. Consequently, \(A\mathcal{S}_\alpha(T)-c_{\alpha,T}I\) is compact. Since \(v_k\rightharpoonup 0\) in \(H\) due to Bessel's inequality, we deduce that
	\[
	\big(A\mathcal{S}_\alpha(T)-c_{\alpha,T}I\big)v_k
	\longrightarrow 0
	\quad\text{strongly in }H.
	\]
	Hence 
	\begin{align}
		\|A\mathcal{S}_\alpha(T)v_k\|_H \to c_{\alpha,T}\;\text{as}\; k\to\infty, \label{left-hand}
	\end{align}
	due to 
	\begin{align*}
		|\|A\mathcal{S}_\alpha(T) v_k\|_H -c_{\alpha,T}| \leq \|A\mathcal{S}_\alpha(T) v_k -c_{\alpha,T} v_k\|_H.
	\end{align*}
	We now show that the right-hand side of \eqref{est:obs_P-Wright_se} converges to \(0\).	
	First, for every \(t\in(0,T)\) and \(\theta>0\), the operator \(Ae^{-t^\alpha\theta A}\) is compact, since it is diagonal and its eigenvalues satisfy
	\[
	\lambda_n e^{-t^\alpha\theta\lambda_n}\longrightarrow 0
	\qquad\text{as }n\to\infty.
	\]
	Consequently, \(B^* Ae^{-t^\alpha\theta A}\) is also compact (\(B^*\) is bounded). Since \(v_k\rightharpoonup 0\) in \(H\), we deduce that, for every \(t\in(0,T)\) and \(\theta>0\),
	\begin{equation*}
		t^{\alpha-1}\theta M_\alpha(\theta) \|B^{*}Ae^{-t^\alpha\theta A}v_k\|_U\to 0\;\text{as}\; k\to\infty.
	\end{equation*}
	Applying the semigroup criterion \eqref{semigroup criterion}, we obtain
	\begin{align*}
		t^{\alpha-1}\theta M_\alpha(\theta) \|B^{*}Ae^{-t^\alpha\theta A}v_k\|_U&\leq M t^{\alpha-1}\theta^{1-\gamma} M_\alpha(\theta)t^{-\alpha\gamma}\\
		&=M \theta^{1-\gamma} M_\alpha(\theta)t^{(1-\gamma)\alpha-1}.
	\end{align*}
	This upper bound is independent of $k$, and belongs to $L^1((0, \infty)\times (0,T))$, since $\gamma<1$. More precisely, using the identity \eqref{eq:M-Wright-moments}, we obtain
	\begin{equation*}
		\int_0^T \int_0^\infty \theta^{1-\gamma} M_\alpha(\theta)t^{(1-\gamma)\alpha-1}\mathrm{d} \theta
		\mathrm{d} t=\frac{T^{(1-\gamma)\alpha}\Gamma(2-\gamma)}{(1-\gamma)\alpha\Gamma(\alpha(1-\gamma)+1)}.
	\end{equation*}
	Dominated convergence yields
	\begin{equation}\label{Right-hand}
		\int_0^T \int_0^\infty t^{\alpha-1}\theta M_\alpha(\theta) \|B^{*}Ae^{-t^\alpha\theta A}v_k\|_U\mathrm{d} \theta
		\mathrm{d} t\to 0\quad\text{as}\; k\to\infty.
	\end{equation}
	Combining \eqref{left-hand} and \eqref{Right-hand} and passing to the limit as \(k\to \infty\), we obtain
	\[
	c_{\alpha,T}=\frac{1}{\Gamma(1-\alpha)T^\alpha}\leq 0,
	\]
	which is a contradiction, since \(\Gamma(1-\alpha)>0\) for every \(\alpha\in(0,1)\) and \(T>0\). Consequently, the inequality \eqref{est:obs_P-Wright_se} cannot hold, so the observability inequality \eqref{est:obs_o} also fails.
\end{proof}
\begin{remark}
	The interior null controllability of the classical heat equation is not covered by Theorem \ref{thmnc}. In the case $\alpha = 1$, the operator $Ae^{-TA}$ is compact, but it has no positive multiple of the identity as a leading part; $c_{1,T}=0$. Thus the preceding contradiction
	is specific to $0 < \alpha < 1$.
\end{remark}
\subsection{\textbf{Full actuation control}}
\begin{theorem} \label{tm:Full}
	Let $U=H$ and $B=I$. Then the system \eqref{sys:frac time} is null controllable in $H$ by controls $u\in L^\infty(0,T;U)$.
\end{theorem}
Let \(y_0\in H\) be the initial state to be controlled. The solution at the final time \(T\) is given by 
\begin{equation*}
	\begin{split}
		y(T)&=\mathcal{S}_\alpha (T)y_0 + \int_{0}^{T}\mathcal{P}_\alpha (T-s)u(s)\mathrm{d} s.
	\end{split}
\end{equation*}
We may seek a time-independent control, i.e., \(u(s)=u\in H\), such that
\begin{equation}
	\begin{split}
		\mathcal{S}_\alpha (T)y_0 + \int_{0}^{T}\mathcal{P}_\alpha (s)u\,\mathrm{d} s=0.
	\end{split}
\end{equation}
Thus, we investigate the operator
\[
\int_0^T \mathcal{P}_\alpha(s)(\cdot)\,\mathrm{d}s.
\]
\begin{lemma}
	Assume that \(A\) is invertible. Then
	\[
	\int_0^T \mathcal{P}_\alpha(s)(\cdot)\mathrm{d}s=A^{-1}(I-\mathcal{S}_\alpha(T)).
	\]
\end{lemma}
\begin{proof}
	For all $s>0$ and $u\in H$, we have
	\begin{align*}
		\mathcal{P}_\alpha(s)u=s^{\alpha-1}\sum_{n=0}^{\infty}\left\langle u, e_n\right\rangle E_{\alpha, \alpha}\left(-\lambda_n s^\alpha\right)e_n.
	\end{align*}
	We begin by justifying the interchange of the infinite sum and the integral, which follows from the dominated convergence theorem for Bochner integrals. Indeed, define
	\[
	\mathcal P_{\alpha,N}(s)u
	=s^{\alpha-1}\sum_{n=0}^{N}
	\langle u,e_n\rangle
	E_{\alpha,\alpha}(-\lambda_n s^\alpha)e_n.
	\]
	Since \(E_{\alpha,\alpha}(-t)\) is bounded for \(t\geq 0\) by $\frac{1}{\Gamma(\alpha)}$, for every \(s\in(0,T)\), we have
	\[
	\begin{aligned}
		\|\mathcal P_{\alpha,N}(s)u\|_H
		&\leq \frac{1}{\Gamma(\alpha)} s^{\alpha-1}
		\left(\sum_{n=0}^{N}|\langle u,e_n\rangle|^2\right)^{1/2}\\
		&\leq \frac{1}{\Gamma(\alpha)} s^{\alpha-1}\|u\|_H.
	\end{aligned}
	\]
	Moreover, since \(0<\alpha<1\), the function \(s\mapsto s^{\alpha-1}\) belongs to \(L^1(0,T)\). By the dominated convergence theorem for Bochner integrals, we obtain
	\[
	\begin{aligned}
		\int_0^T\mathcal P_\alpha(s)u\,\mathrm ds
		&=\lim_{N\to\infty}
		\int_0^T\mathcal P_{\alpha,N}(s)u\,\mathrm ds\\
		&=\sum_{n=0}^{\infty}\langle u,e_n\rangle
		\left(\int_0^T s^{\alpha-1}
		E_{\alpha,\alpha}(-\lambda_n s^\alpha)\,\mathrm ds\right)e_n.
	\end{aligned}
	\]
	Using the formula \eqref{Der_formula} and termwise integration, we obtain
	\[
	\begin{aligned}
		\int_0^T\mathcal P_\alpha(s)u\,\mathrm ds
		&=-\sum_{n=0}^{\infty}\langle u,e_n\rangle
		\frac{1}{\lambda_n}
		\int_0^T\frac{\mathrm d}{\mathrm ds}
		E_{\alpha,1}(-\lambda_n s^\alpha)\,\mathrm ds\,e_n\\
		&=-\sum_{n=0}^{\infty}\langle u,e_n\rangle
		\frac{1}{\lambda_n}
		\left[E_{\alpha,1}(-\lambda_n T^\alpha)-1\right]e_n\\
		&=\sum_{n=0}^{\infty}\frac{\langle u,e_n\rangle}{\lambda_n}e_n
		-\sum_{n=0}^{\infty}\frac{\langle u,e_n\rangle}{\lambda_n}
		E_{\alpha,1}(-\lambda_n T^\alpha)e_n.
	\end{aligned}
	\]
	Moreover, since \(A e_n=\lambda_n e_n\), the spectral representation of \(A^{-1}\) yields
	\[
	A^{-1}u=\sum_{n=0}^{\infty}
	\frac{\langle u,e_n\rangle}{\lambda_n}e_n,\quad u\in H.
	\]
	Consequently, 
	\[
	\begin{aligned}
		\int_0^T\mathcal P_\alpha(s)u\,\mathrm ds
		&=A^{-1}u-A^{-1}\mathcal S_\alpha(T)u\\
		&=A^{-1}\bigl(I-\mathcal S_\alpha(T)\bigr)u.
	\end{aligned}
	\]
\end{proof}
\begin{proof}[\textbf{Proof of Theorem} \ref{tm:Full}]
	Let \(y_0\in H\) be an initial state to be controlled. As indicated above, it suffices to seek a time-independent control \(u\in H\), that is, \(u(s)=u\) for all \(s\in[0,T]\), such that
	\begin{align}
		\mathcal S_\alpha(T)y_0+
		\int_0^T\mathcal P_\alpha(s)u\,\mathrm ds=0.
		\label{Terminal_state_zero}
	\end{align}
	If \(A\) is invertible, by the preceding lemma, we have
	\[
	\int_0^T\mathcal P_\alpha(s)u\,\mathrm ds
	=A^{-1}\bigl(I-\mathcal S_\alpha(T)\bigr)u.
	\]
	Moreover, by the third assertion of Lemma \ref{lm:operato_solution}, \(\mathcal S_\alpha(T)y_0\in \mathcal{D}(A)\).
	Furthermore, by the Neumann series theorem, since $\|\mathcal{S}_\alpha(T)\|_{\mathcal{L}(H)}=\displaystyle\sup_{n\in\mathbb{N}}
	E_{\alpha,1}(-\lambda_nT^\alpha)=E_{\alpha,1}(-\lambda_0 T^\alpha)<1$, the operator \(I-\mathcal S_\alpha(T)\) is boundedly invertible on \(H\). We may therefore choose
	\[
	u=-\bigl(I-\mathcal S_\alpha(T)\bigr)^{-1}
	A\mathcal S_\alpha(T)y_0.
	\]
	This choice yields
	\[
	\begin{aligned}
		y(T)
		&=\mathcal S_\alpha(T)y_0
		+A^{-1}\bigl(I-\mathcal S_\alpha(T)\bigr)u\\
		&=\mathcal S_\alpha(T)y_0-A^{-1}A\mathcal S_\alpha(T)y_0\\
		&=0.
	\end{aligned}
	\]
	If \(A\) is not invertible, we proceed similarly, taking into account the presence of zero eigenvalues. Indeed, using the fact that
	\[
	\int_0^T \mathcal{P}_\alpha(s)e_n\,\mathrm{d}s=
	\begin{cases}
		\displaystyle\frac{1-E_{\alpha,1}(-\lambda_n T^\alpha)}{\lambda_n}e_n,
		&\text{if }\lambda_n\neq 0,\\[2mm]
		\displaystyle\frac{T^\alpha}{\Gamma(\alpha+1)}e_n,
		&\text{if }\lambda_n=0,
	\end{cases}
	\]
	and projecting the terminal state equation \eqref{Terminal_state_zero} onto the eigenbasis, we can choose a time-independent control \(u=\displaystyle\sum_{n\in\mathbb N}u_ne_n\in H\), where
	\[
	\label{exp_control}
	u_n=
	\begin{cases}
		\displaystyle
		-y_{n,0}E_{\alpha,1}(-\lambda_nT^\alpha)
		\frac{\lambda_n}{1-E_{\alpha,1}(-\lambda_nT^\alpha)},
		&\text{if }\lambda_n\neq 0,\\[3mm]
		\displaystyle
		-y_{n,0}E_{\alpha,1}(-\lambda_nT^\alpha)
		\frac{\Gamma(\alpha+1)}{T^\alpha},
		&\text{if }\lambda_n=0,
	\end{cases}
	\]
	and $y_{n,0}:=\langle y_0, e_n\rangle_H$.
	By the asymptotic expansion \eqref{asymptotic expansions1}, we have
	\[
	\lambda_n E_{\alpha,1}(-\lambda_nT^\alpha)
	\longrightarrow
	\frac{1}{\Gamma(1-\alpha)T^\alpha},
	\qquad n\to\infty.
	\]
	Consequently, 
	\[
	u_n\sim -\frac{1}{\Gamma(1-\alpha)T^\alpha}y_{n,0}, \qquad n\to\infty.
	\]
	Thus, the series
	\[
	u=\sum_{n\in\mathbb N}u_ne_n
	\]
	converges in \(H\).
	By construction, this choice of control yields $y(T)=0$.	
	Thus, in both cases, the system is null controllable at time \(T\) by means of a time-independent control.
\end{proof}
\begin{remark} \label{B_right invert}
	Theorem \ref{tm:Full} can be extended to operators \(B\in\mathcal{L}(H)\) admitting a right inverse $R\in \mathcal{L}(H)$. Indeed, in this case, if \(u\) is a null control for the system associated with \((A,I)\), then \(R u\) is a null control for the system associated with \((A,B)\).
\end{remark}
\section{Application to the time-fractional heat equation}
\label{Sec5}
\subsection{\textbf{Terminal controllability for time-fractional heat equation}}
In this section, we study the lack of null controllability for the following time-fractional heat equation:
\begin{equation}\label{sys:frac time_heat}  
	\begin{cases}
		\partial^{\alpha}_{0,t} y -\Delta y =\mathds{1}_{\omega} u,& \mbox{ in } \Omega_T,\\
		y=0, & \mbox{ on } \Gamma_T ,\\
		y(0,\cdot)=y_0,& \mbox{ in } \Omega.
	\end{cases}
\end{equation}
Here $\partial^{\alpha}_{0,t} y$ denotes the Caputo fractional derivative of order $\alpha\in (0,1)$, $T>0$ is a fixed time horizon. Let \(\Omega\subset \mathbb{R}^N\) ($N\ge 1$) be a nonempty bounded open set with a boundary \(\partial\Omega\),
$\Omega_T=(0,T)\times\Omega$, $\Gamma_T=(0,T)\times\partial\Omega$, $\omega\subset \Omega$ a measurable subset of positive measure used as the control region, and $\mathds{1}_{\omega}$ the indicator function of $\omega$.
The system \eqref{sys:frac time_heat} can be written in the abstract form \eqref{sys:frac time} by setting
\[
H=L^2(\Omega),\qquad U=L^2(\omega),
\]
and considering the positive Dirichlet Laplacian
\[
A=-\Delta,\qquad
\mathcal{D}(A)=\{\varphi\in H_0^1(\Omega) \colon \Delta\varphi\in L^2(\Omega)\},
\]
which is self-adjoint and has compact resolvent. Note that, if $\Omega$ is smooth enough (for example of class $C^2$), then $\mathcal{D}(A)=H^2(\Omega)\cap H_0^1(\Omega)$.
The control operator \(B:U\to H\) is defined as the extension by zero outside \(\omega\), namely,
\[
Bu=\mathds{1}_{\omega}u,\qquad u\in U.
\]
Then 
\[
B^*v=v|_{\omega},\qquad v\in H.
\]
If $\Omega\setminus\overline{\omega}$ is nonempty, we can choose a nonempty open set \(O\) such that
\[
\overline{O}\subset \Omega\setminus\overline{\omega}.
\]
In particular, by choosing \(O\) sufficiently small, we may ensure that
\[
d:=\operatorname{dist}(O,\omega)>0.
\]
We define the subspace
\[
E:=\left\{v\in L^2(\Omega):
v=0\ \text{a.e. in }\Omega\setminus O\right\}.
\]
Then \(E\) is a closed, infinite-dimensional subspace of \(H=L^2(\Omega)\). Moreover,
\[
C_c^\infty(O)\subset E\cap \mathcal{D}(A),
\]
and \(C_c^\infty(O)\) is dense in \(E\) with respect to the \(L^2(\Omega)\)-norm. Consequently, \(E\cap \mathcal{D}(A)\) is dense in \(E\). Under the assumption that \(\Omega\setminus\overline{\omega}\neq\emptyset\), we have the following lemma.
\begin{lemma} \label{lm:heat_semigroup criterion}
	There is a constant $M>0$ such that:
	\begin{equation}
		\|B^{*}Ae^{-sA}v\|_{U}\leq M \|v\|_H,\quad s>0,\quad v\in E. \label{heat_semigroup criterion}
	\end{equation}
\end{lemma}
\begin{proof}
	Since every $v\in E$ vanishes almost everywhere outside $O$, the Davies–Gaffney estimates (also known as \(L^2\)-\(L^2\) off-diagonal estimates) applies to $A$; see \cite[Proposition 4.2]{Egert18} and \cite[Example 3.9]{terElst}. We refer to Appendix \ref{Appendix:B} for further details. We obtain
	\begin{align}
		\|B^{*}Ae^{-sA}v\|_{U}=&\|A e^{-sA} v\|_{L^2(\omega)} \nonumber\\
		\leq& \frac{C}{s} e^{-c\frac{d^2}{s}}\|v\|_{L^2(O)} \nonumber\\
		=& \frac{C}{s} e^{-c\frac{d^2}{s}}\|v\|_{L^2(\Omega)},\quad s>0,\quad v\in E.
	\end{align}
	Since \(d>0\), the function \(s\mapsto \frac{1}{s} e^{-\frac{cd^2}{s}}\) is bounded on \((0,\infty)\) by \(\frac1{ecd^2}\). Consequently, we conclude that \eqref{heat_semigroup criterion} holds.
\end{proof}
As a consequence of Theorem \ref{thmnc} ($\gamma=0$) and Theorem \ref{tm:Full}, we obtain the following result:
\begin{theorem} \label{tm:noweakconheat} 
	Let $0<\alpha<1$. Then
	\begin{enumerate}
		\item If $\Omega\setminus\overline{\omega}$ is nonempty, then the system \eqref{sys:frac time_heat} is not null controllable in $L^2(\Omega)$ by controls $u\in L^\infty(0,T;L^2(\omega))$.
		\item If $\omega=\Omega$, then the system \eqref{sys:frac time_heat} is null controllable in $L^2(\Omega)$ by controls $u\in L^\infty(0,T;L^2(\Omega))$.
	\end{enumerate}
\end{theorem}
\begin{remark}
	This theorem can be extended to a broader class of positive self-adjoint operators with compact resolvent that satisfy the Davies–Gaffney estimates (see Appendix \ref{Appendix:B}), including elliptic divergence-form operators and classical degenerate elliptic operators in one dimension.
\end{remark}
\subsection{\textbf{A counterexample to the observability estimate of \cite{xue2017observability}}}\label{subsecxue}
Now, we briefly criticize Xue's paper \cite{xue2017observability}, where the author claimed terminal null controllability for the time-fractional heat equation \eqref{sys:frac time_heat}. The proof of the main result contains serious issues that we discuss below.
First, we give a direct counterexample to the observability inequality in Theorem 1.1 of \cite{xue2017observability}, adopting the same notation as in that paper. This theorem allows every measurable observation set of positive measure inside $B_R(x_0)\times (0, T)$. In particular, it allows
$$
\omega=D\times(0, T/2), \quad D=B_R(x_0), \quad B_{4 R}(x_0) \subset \Omega,
$$
where $x_0\in \Omega$ and $R\in (0,1]$. Let $-\Delta e_j=\lambda_j e_j$, with $\left\|e_j\right\|_{L^2(\Omega)}=1$, and choose terminal datum $\varphi_{T,j}=e_j$. The solution of the adjoint problem is given by
$$
\varphi_j(x,t)=(T-t)^{\alpha-1} E_{\alpha, \alpha}\left(-\lambda_j(T-t)^\alpha\right) e_j(x) .
$$
The observability inequality $(1.4)$ in \cite{xue2017observability} reads as follows: 
\begin{align*}
	\left\|I_T^{1-\alpha} \varphi_j(\cdot,0)\right\|_{L^2(\Omega)}\le C \int\int_{D\times(0, T/2)}|\varphi_j(x, t)|\mathrm{d}x\mathrm{d}t.
\end{align*}
Since $\left\|e_j\right\|_{L^1(D)} \leq|D|^{1 / 2}$, $E_{\alpha,\alpha}(-t)$ is positive, by the formula \eqref{Der_formula}, it follows
\begin{align*}
	\int\int_{D\times(0, T/2)}|\varphi_j(x, t)|\mathrm{d}x\mathrm{d}t&\le \frac{|D|^{1 / 2}}{\lambda_j}(E_{\alpha,1}(-\lambda_j (T/2)^\alpha) - E_{\alpha,1}(-\lambda_j T^\alpha)).
\end{align*}
On the other hand,
\begin{align*}
	\left\|I_T^{1-\alpha} \varphi_j(\cdot,0)\right\|_{L^2(\Omega)}=E_{\alpha, 1}\left(-\lambda_j T^\alpha\right).
\end{align*}
Consequently,
\begin{align*}
	\lambda_j E_{\alpha, 1}\left(-\lambda_j T^\alpha\right)\le C |D|^{1 / 2}(E_{\alpha,1}(-\lambda_j (T/2)^\alpha)- E_{\alpha,1}(-\lambda_j T^\alpha)).
\end{align*}
Using \eqref{asymptotic expansions1}, we obtain
\begin{align*}
	\frac{T^{-\alpha}}{\Gamma(1-\alpha)}\le 0,
\end{align*}
which is impossible. This disproves Theorem 1.1 in \cite{xue2017observability} independently of its proof.
To explain the source of the error, we fix $0<\alpha<1$ and let
\[
D_\alpha(\zeta)=1+2\zeta^\alpha\cos(\alpha \pi)+\zeta^{2\alpha}.
\]
We recall the truncated expression defined in \cite{xue2017observability}:
\begin{equation}\label{2.2xue}
	E_{\alpha, 1}^1\left(-s^\alpha\right)=\frac{\sin(\alpha \pi)}{\pi} \int_1^{\infty} \frac{\zeta^\alpha}{D_\alpha(\zeta)} e^{-\zeta s} \mathrm{d} \zeta .
\end{equation}
Note that the correct truncated expression should contain $\zeta^{\alpha-1}$ instead of $\zeta^\alpha$. This error came from Lemma 2.1-(3) in \cite{xue2017observability} (taken from formula (7.3) in \cite{Haubold11}) for the integral representation of the Mittag--Leffler function. We refer to \cite{GM97}, (3.24)--(3.25), for the correct formula. Then, we also recall:\medskip

\noindent\textbf{Claim in \cite[Lemma 2.3]{xue2017observability}:}
Let $\alpha \in(0,1), C_0 \in(0,1)$ and $T>0$. Then there exist constants $A=A\left(T, C_0\right)>0$ and $B=B\left(T, C_0\right)>0$ such that, for $t \in\left[C_0 T, T\right]$
\begin{equation}\label{2.3xue}
	A E_{\alpha, 1}\left(-\lambda_j t^\alpha\right) \leq E_{\alpha, 1}^1\left(-\lambda_j t^\alpha\right) \leq B E_{\alpha, 1}\left(-\lambda_j t^\alpha\right), \quad j=1,2, \cdots .
\end{equation}
This claim cannot be true. Indeed, the denominator $D_\alpha(\zeta)$ is positive on $[1,\infty)$, and $\frac{\zeta^\alpha}{D_\alpha(\zeta)}$ is bounded on that interval. Consequently
\[
0<E_{\alpha, 1}^1\left(-s^\alpha\right)\le C_\alpha\frac{e^{-s}}s,
\qquad
\frac{E_{\alpha, 1}^1\left(-s^\alpha\right)}{E_{\alpha, 1}\left(-s^\alpha\right)}\longrightarrow0
\quad(s\to\infty),
\]
because $E_{\alpha, 1}\left(-s^\alpha\right)\sim \frac{s^{-\alpha}}{\Gamma(1-\alpha)}$ as $s\to \infty$. This disproves the claimed estimate \eqref{2.3xue} and Lemma 2.3 in \cite{xue2017observability}.
Moreover, the correct integral representation is
\[
E_{\alpha, 1}\left(-s^\alpha\right)=\frac{\sin(\alpha\pi)}\pi
\int_0^\infty\frac{\zeta^{\alpha-1}}{D_\alpha(\zeta)}
e^{-s\zeta}\mathrm{d}\zeta.
\]
Replacing $\zeta^{\alpha-1}$ by $\zeta^\alpha$, as in \cite{xue2017observability} Lemma 2.1(3), instead produces $-(E_{\alpha, 1}\left(-s^\alpha\right))'$. Correcting that power does not rescue a comparison with the truncated integral, because the truncation still has exponential decay.
\section{Conclusion}\label{Sec6}
We have established abstract criteria for the failure of terminal null controllability with controls in $L^\infty(0,T;U)$ for Caputo evolution equations of order $0<\alpha<1$ on an infinite-dimensional Hilbert space. The governing operator is positive and self-adjoint with compact resolvent, and the control operator is bounded. The main criterion combines Mittag--Leffler asymptotics, compactness, and subordination to disprove the necessary $L^1$-in-time observability inequality. A semigroup estimate on an infinite-dimensional subspace provides the integrable bound needed to treat observations arbitrarily close to the terminal time.

For the time-fractional diffusion equation with homogeneous Dirichlet boundary conditions, the abstract criterion
applies when the spatial control region $\omega$ is separated from a nonempty open subset of the domain. Under this geometric assumption, terminal null controllability fails with controls in $L^\infty(0,T;L^2(\omega))$, for every $T>0$ and every $0<\alpha<1$. The same conclusion holds for controls in $L^\infty((0,T)\times\omega)$.

The assumptions on the control configuration are essential. Full actuation, and more generally the existence of a bounded right
inverse for the control operator, permits terminal null controllability through an explicit time-independent control. Fractional memory
alone therefore does not prevent the state from reaching zero at a prescribed time. Our results concern this terminal condition and
must be distinguished from the stronger requirement that the system remain at rest after the control is switched off. Together, the
positive and negative results identify the role of the interaction between the spectral behavior of the dynamics and the action of
the control.

Further directions include extending these criteria to non-self-adjoint generators and unbounded boundary control operators, and quantifying the cost of approximate null controls. Such estimates could also clarify how the obstruction manifests
itself in finite-dimensional approximations and numerical control procedures.
\appendix
\renewcommand{\thesection}{\Alph{section}}
\counterwithin{theorem}{section}
\renewcommand{\thetheorem}{\thesection.\arabic{theorem}}
\section{Davies-Gaffney estimates} \label{Appendix:B}
In this appendix, we recall some useful facts on Davies-Gaffney estimates used in Section \ref{Sec5}.

Let \((\Omega,d,\mu)\) be a metric measure space and \(H=L^2(\Omega)\). Let \(A\) be a nonnegative self-adjoint operator on \(H\).
\begin{definition} \label{df:Davies–Gaffney estimate}
	We say that \((e^{-tA})_{t\ge 0}\) satisfies the Davies–Gaffney estimate if there exist constants \(C,c>0\) such that, for all measurable sets \(E,F\subset \Omega\), all \(t>0\), and all \(f,g\in L^2(\Omega)\) supported respectively in \(E,F\),
	\begin{align}
		\left|\langle e^{-tA}f,g\rangle\right|
		\leq C\exp\left(-\frac{d(E,F)^2}{ct}\right)
		\|f\|_{L^2(\Omega)}\|g\|_{L^2(\Omega)}, \label{Davies-Gaffney estimates}
	\end{align}
	where
	\begin{align}
		d(E,F):=\inf_{(x,y)\in E\times F} d(x,y).
	\end{align}
\end{definition}
Obviously, the Davies–Gaffney estimates are equivalent to
\begin{align}
	\|\mathds{1}_{F}e^{-tA}\mathds{1}_{E}\|_{\mathcal{L}(H)}
	\leq C\exp\left(-\frac{d(E,F)^2}{ct}\right). \label{equi_Davies-Gaffney estimates}
\end{align}
\begin{remark}
	Davies–Gaffney estimates are precisely \(L^2\)-\(L^2\) off-diagonal estimates. The term off-diagonal estimates is more general, as it also refers to estimates of operators from \(L^p\) to \(L^q\), for various values of \(p\) and \(q\) (see Definition 4.1 in \cite{Egert18}).
\end{remark}
Examples of families of operators whose associated semigroups satisfy the Davies–Gaffney estimates include:
\begin{itemize}
	\item Second-order elliptic self-adjoint operators in divergence form \cite{Egert18}.
	\item Laplace–Beltrami operators on complete Riemannian manifolds (see \cite{Da2, Ga}).
\end{itemize} 
\begin{proposition}[Proposition~3.1 in \cite{Hofmann}]\label{P3.1}
	Assume that:
	\begin{enumerate}
		\item $A$ is a non-negative self-adjoint operator on $H$;
		\item $(e^{-tA})_{t\ge 0}$ satisfies the Davies–Gaffney estimate \eqref{Davies-Gaffney estimates}.
	\end{enumerate}
	Then, the family of operators $(tAe^{-tA})_{t> 0}$ satisfies the Davies–Gaffney estimate \eqref{Davies-Gaffney estimates}.
\end{proposition}
\footnotesize
\bibliographystyle{siam} 
\bibliography{Schravg}
\end{document}